\documentclass[10pt,twoside]{IEEEtran}
\usepackage[comma,numbers,square,sort&compress]{natbib}
\usepackage{graphicx}
\usepackage{amsmath}
\usepackage{epsfig,graphicx,amssymb}
\usepackage{color}
\usepackage{txfonts}
\usepackage{amssymb}
\usepackage{amsmath}
\usepackage{multirow}
\usepackage{amscd,graphicx,array,dsfont,texdraw,tikz}%
\usepackage{arydshln}
\usepackage{cuted}
\usepackage{stfloats}
\usepackage[caption=false,position=bottom]{subfig}
\newtheorem{assumption}{Assumption}
\newtheorem{definition}{Definition}
\newtheorem{remark}{Remark}

\newtheorem{theorem}{Theorem}
\newtheorem{lemma}{Lemma}

\newtheorem{example}{Example}

\begin{document}
\title{Prescribed-time constrained distributed optimization over weight-unbalanced directed graphs: an enhanced zero-gradient-sum approach }
\author{He Wang,~\IEEEmembership{Member,~IEEE}, Guanrong Chen,~\IEEEmembership{Life Fellow,~IEEE},~Huifen Hong,~\IEEEmembership{Member,~IEEE},~Wenwu Yu,~\IEEEmembership{Senior Member,~IEEE}
\thanks{This work was supported by the National Key R\&D Program of China under Grant No. 2022ZD0120002, the National Natural Science Foundation of China under Grant Nos. 62203112, 62203232, 62233004 and 62073076, in part by Natural Science Foundation of Nanjing University of Posts and Telecommunications under Grant NY225125, and in part by the Fundamental Research Funds for the Central Universities under Grant 2242023R40010. (Corresponding authors: Wenwu Yu and Huifen Hong.)}
\thanks{H. Wang and W. Yu are with the School of Mathematics, Southeast University, Nanjing 210096, China, and also with Purple Mountain Laboratories, Nanjing 211111, China (e-mails: wanghe91@seu.edu.cn; wwyu@seu.edu.cn).}
\thanks{G. Chen is with the Department of Electrical Engineering, City University of Hong Kong, Hong Kong SAR, China (e-mail: eegchen@cityu.edu.hk).}
\thanks{H. Hong is with the College of Automation, Nanjing University of Posts and Telecommunications, Nanjing 210023, China  (honghuifen@njupt.edu.cn). }
}
\maketitle

\begin{abstract}
This paper studies the prescribed-time distributed optimization problem over weight-unbalanced directed graphs. To address the difficulty caused by graph imbalance, a distributed estimator is first designed to recover the left eigenvector associated with the zero eigenvalue of the Laplacian matrix within a prescribed time. Based on this estimator, an enhanced zero-gradient-sum  optimization algorithm is proposed, which achieves prescribed-time convergence over weight-unbalanced digraphs while allowing free initialization of the optimization states. The convergence is accomplished in two stages. In the first stage, the estimator obtains the required left eigenvector exactly within the prescribed time $T_1$, and simultaneously each agent reaches the minimizer of its local cost function. In the second stage, neighbor interactions drive all agents to the global minimizer within another prescribed time $T_2$. Consequently, all agents reach the global optimum within the user-specified time $T_1+T_2$, without requiring special initialization. Furthermore, the proposed enhanced zero-gradient-sum framework is extended to equality-constrained distributed optimization over general directed graphs, in which only the local constraint matrices are required to be of full row-rank, consequently accommodating redundant constraints across agents. The effectiveness of the proposed algorithms is demonstrated through numerical simulations.

\end{abstract}
\begin{keywords}
Distributed optimization, prescribed-time convergence, zero-gradient-sum approach, weight-unbalanced directed graph
\end{keywords}

\section{Introduction}
Recent years have seen a surge of research into distributed optimization (DO) for continuous MASs, owing to its widespread applications in such  areas as multi-robot task assignment \cite{sho2023} and resource allocation \cite{zhu2021}. DO enables agents in a network to jointly minimize a global objective and agree on an optimal point, using nothing more than local computations and neighbor-to-neighbor information exchange. In the design of DO algorithms, convergence rate and communication graph topology are the two pivotal determinants of performance.

The convergence rate is a primary criterion for evaluating the performance of DO algorithms. Accordingly, existing distributed methods fall into two broad categories: those that only asymptotically approach the optimum as time tends to infinity \cite{lu2012,zhu2019,li2022,hong2022,liuchen2025}, and those that can achieve an optimal solution in finite time \cite{feng2020,wangyu2022,zhu2024,chenwang2023}. In practice, finite-time algorithm development is  more desirable.
For this purpose, a finite-time zero-gradient-sum (ZGS) algorithm was proposed in \cite{feng2020} through the integration of homogeneous theory and integral sliding-mode control for undirected graphs;
a finite-time optimization algorithm was proposed in \cite{wangyu2022} by designing distributed average tracking algorithm for every agent to locally estimate the average gradient of all individual cost functions over general directed graphs; a finite-time time-varying DO algorithm was proposed in \cite{zhu2024} by using both in-neighbor and out-neighbor information for  directed graphs.
Fixed-time stability \cite{pol2012}, an extension of finite-time stability, has been employed in the design of fixed-time DO algorithms \cite{chen2018,chen2022,wu2022,wang2020,bai2021,chenyang2022} to ensure that the convergence time remains uniformly bounded with respect to the initial states. 
Specifically, several fixed-time algorithms for the optimal resource allocation problem were presented in \cite{chen2018,chen2022}, which require each agent to access the gradients of its one-hop and two-hop neighbors' local cost functions.
 Two different fixed-time ZGS algorithms were proposed in \cite{wu2022,wang2020}, where the algorithm in  \cite{wu2022} possesses the connectivity-preserving property and the algorithm in  \cite{wang2020} is robust to initial states. All the graphs considered in \cite{chen2018,chen2022,wu2022,wang2020} are undirected. For weight-balanced digraphs, \cite{bai2021} proposed a fixed-time DO algorithm for the economic dispatch problem and \cite{chenyang2022} presented a penalty-based  distributed subgradient algorithm for optimization problems subject to a global inequality constraint.

It is noted that the convergence time for fixed-time algorithms is subject to the parameter choice and cannot be predetermined, while its theoretical upper bound is often overly conservative. This necessitates the development of  efficient prescribed-time algorithms to meet practical requirements \cite{shiyu2025,chen2025,shifan2025,yue2025}. 
To address constrained DO, \cite{shiyu2025} put forward an extended ZGS approach that supports free initialization and delivers desirable convergence guarantees.
In \cite{chen2025}, a fully distributed algorithm capable of achieving prescribed-time convergence was proposed for DO problems with time-varying cost functions.
In \cite{shifan2025}, a ZGS algorithm was designed, with a desirable prescribed-time convergence rate, and robustness to initial states.
In \cite{yue2025}, a predefined-time algorithm was constructed for resource allocation problems with time-varying cost functions. The algorithms proposed in \cite{shiyu2025,chen2025,shifan2025,yue2025} require that the communication graph can be either undirected or directed but must be weight-balanced.

The foregoing analysis indicates that the existing DO algorithms with fixed-time or prescribed-time convergence all require the underlying communication graph to be either undirected \cite{chen2018,chen2022,wu2022,wang2020,shiyu2025,chen2025} or weight-balanced \cite{bai2021,chenyang2022,shifan2025,yue2025}. 
Extending fixed- or prescribed-time DO to weight-unbalanced digraphs is hampered by a key obstacle: the algorithms need to use the left eigenvector associated with the zero eigenvalue of the Laplacian matrix, yet available estimators for this eigenvector converge only asymptotically.

This paper aims to solve the prescribed-time DO problem over general weight-unbalanced digraphs. A distributed estimator is first constructed, which enables each agent to acquire the left eigenvector associated with the zero eigenvalue of the Laplacian matrix within a user-defined prescribed time. Leveraging this estimator, a novel ZGS-based DO algorithm is developed, which achieves exact convergence at the prescribed time over weight-unbalanced graphs, while maintaining robustness with respect to initial conditions. Furthermore, the proposed enhanced ZGS approach is extended to solve DO problems subject to equality constraints. 

The contributions are summarized as follows. 
\begin{enumerate}
\item First, compared with existing finite-time DO schemes for weight-unbalanced directed graphs \cite{wangyu2022,zhu2024}, the proposed algorithm has a simpler structure, since it does not require both in-neighbor and out-neighbor information, nor distributed average tracking for estimating the global average gradient. Moreover, it guarantees a user-prescribed convergence time that is independent of both initial conditions and system parameters.
\item Second, existing ZGS algorithms with fast convergence \cite{feng2020,wu2022,wang2020,shiyu2025,shifan2025} are limited  to undirected or weight-balanced digraphs. In this work, the ZGS method is extended to general weight-unbalanced digraphs with free initialization. An enhanced ZGS algorithm is further developed for constrained problems over general directed graphs, where only  local constraint matrices need to be of full row-rank, allowing the global constraint matrix to be rank-deficient and accommodating redundant constraints across agents.
\end{enumerate}

The remainder of this paper is structured as follows. Section II introduces the mathematical preliminaries and states the problem formulation. Section III details the main theoretical findings on prescribed-time DO algorithms. Simulation examples are provided in Section IV to demonstrate the proposed approach. Finally, Section V concludes the paper.

\section{Preliminaries and problem statement}
\subsection{Notation} 
Let $\mathcal{R}^n$ and $\mathcal{R}^{q\times n}$ denote the sets of $n$-dimensional real vectors  and  $q\times n$-dimensional real matrices, respectively. For simplicity, denote $\mathcal{R}^1$ as $\mathcal{R}$. The set of nonnegative real numbers is denoted by  $\mathcal{R}^{+}$.
For a matrix $A$, $A^T$ stands for its transpose.
Denote by $||x||$ the Euclidean norm of $x\in \mathcal{R}^{n}$.
Define $\mathbf{0}_n=(0,0,\cdots,0)^T\in \mathcal{R}^{n}$ and $\mathbf{1}_n=(1,1,\cdots,1)^T\in \mathcal{R}^{n}$.
 Let $\mathcal I_n=\{1,2,\cdots,n\}$ for any arbitrary integer $n\geq 1$.
The identity matrix in $\mathcal{R}^{n\times n}$  is denoted by $I_n$. $Q\succeq 0$ represents  a positive semidefinite matrix.
For a differentiable function $f$, its gradient and Hessian are denoted by $\nabla f$ and $\nabla^2f$, respectively.
\subsection{Graph theory}
Consider a weighted directed graph $\mathcal{G}=(\mathcal{V}, \mathcal E,\mathcal{A})$, with node set $\mathcal{V}=\{v_1,v_2,\cdots,v_N\}$, edge set $\mathcal E\subseteq \mathcal{V}\times \mathcal{V}$, and nonnegative adjacency matrix $\mathcal{A}=(a_{ij})_{N\times N}$.  Each directed edge $e_{ij}=(v_i,v_j)$  points from $v_j$ to $v_i$, meaning that $v_i$ can receive information from $v_j$. 
The weights $a_{ij}>0\Leftrightarrow(v_i,v_j)\in\mathcal E$ and it is assumed that no node has a self-loop, i.e., $a_{ii}=0$ for all $i$.
A directed path from $v_i$ to $v_j$   is a sequence of ordered edges $(v_j,v_{j_1}), (v_{j_1},v_{j_2}), \cdots, (v_{j_k},v_{i})$, where the intermediate nodes $v_{j_1},v_{j_2},\cdots,v_{j_k}$  are pairwise distinct. A directed graph $\mathcal{G}$ is strongly connected  if, for any two distinct nodes $v_i, v_j$, there is a directed path from $v_i$  to $v_j$  and a directed path from $v_j$  to $v_i$.
The Laplacian matrix $L=(l_{ij})_{N\times N}$  of graph $\mathcal{G}$ is constructed with off-diagonal entries $l_{ij}=-a_{ij}$ for $i\neq j$,  while its diagonal elements are set to $l_{ii}=\sum_{j=1}^N a_{ij}$ for $i\in\mathcal I_N$.

\begin{lemma}\cite{ol2004,ren2005,mei2016}\label{lemL}
 Given a strongly connected directed graph $\mathcal G$, the associated Laplacian matrix $L\in\mathcal{R}^{N\times N}$ possesses the following properties.
 
 (1) The zero vector is a right eigenvector of $L$, i.e., $L \mathbf{1}_N=\mathbf{0}_N$, and its left eigenvector corresponding to the zero eigenvalue is given by a  positive vector $\omega=(\omega_1, \omega_2, \cdots, \omega_N)^T$ normalized to $\omega^T\mathbf{1}_N=1$, satisfying $\omega^T L=0$.
 
 (2) The matrix $\hat L=\Omega L+L^T\Omega$ with $\Omega={\rm diag}(\omega)$ is positive semidefinite. For any positive vector $\vartheta\in\mathcal R^N$,  $\min_{z^T\vartheta=0,~ z^Tz=1}z^T\hat Lz\geq \frac{\lambda_2(\hat L)}{N},$
  where $\lambda_2(\hat L)>0$ denotes the second smallest eigenvalue of $\hat L$.		
 
 (3) For every $t>0$,  the matrix exponential $e^{-Lt}$ is  nonnegative and  has strictly positive diagonal entries. Furthermore, $\lim_{t\rightarrow\infty}e^{-Lt}=\mathbf{1}_N\omega^T$.
\end{lemma}

\subsection{Convex functions}
This subsection reviews several fundamental facts about convex functions \cite{goe2008,nes2004,boyd2004}.

A twice continuously differentiable function $f : \mathcal{R}^n \rightarrow\mathcal{R}$ is $\theta-$strongly convex
($\theta>0$) provided that, for arbitrary $\varkappa_1,\varkappa_2\in\mathcal R^n$, the following mutually equivalent statements are satisfied:
\begin{subequations}\label{strong}
\begin{align}
f(\varkappa_1)-f(\varkappa_2)-\nabla f(\varkappa_2)^T(\varkappa_1-\varkappa_2)&\geq\frac{\theta}{2}||\varkappa_1-\varkappa_2||^2  \label{eq:1a} \\
(\nabla f(\varkappa_1)-\nabla f(\varkappa_1))^T(\varkappa_1-\varkappa_2)&\geq \theta||\varkappa_1-\varkappa_2||^2\label{eq:1b}\\
\nabla^2 f(\varkappa_1)&\geq \theta I_n\label{eq:1c}.
\end{align}
\end{subequations}

Furthermore, given a convex set $\Omega\in\mathcal R^n$, the following statements are mutually equivalent for all $\varkappa_1,\varkappa_2\in\Omega$ and some constant $\Theta>0$:
\begin{subequations}\label{strong2}
\begin{align}
f(\varkappa_1)-f(\varkappa_2)-\nabla f(\varkappa_2)^T(\varkappa_1-\varkappa_2)&\leq\frac{\Theta}{2}||\varkappa_1-\varkappa_2||^2  \label{eq:2a} \\
(\nabla f(\varkappa_1)-\nabla f(\varkappa_1))^T(\varkappa_1-\varkappa_2)&\leq \Theta||\varkappa_1-\varkappa_2||^2\label{eq:2b}\\
\nabla^2 f(\varkappa_1)&\leq \Theta I_n\label{eq:2c}.
\end{align}
\end{subequations}

\subsection{Useful definitions and supporting lemmas}
Consider a dynamical system,
\begin{eqnarray}\label{eqg}
\begin{aligned}
\dot \chi(t)=g(\chi(t),t), \chi(0)=\chi_0,
\end{aligned}
\end{eqnarray}
with state vector $\chi=(\chi_1,\chi_2,\cdots,\chi_n)^{T}$ and measurable, locally essentially bounded vector field $g(\chi(t),t):\mathcal{R}^n\times\mathcal{R}^{+}\rightarrow\mathcal{R}^n$. In the case where $g(\chi(t),t)$ is nonsmooth,
the Filippov solution concept  \cite{fill1988} is adopted. The origin is supposed to be the unique equilibrium point of the system.

\begin{definition}\cite{wangsong2019}
Global prescribed-time stability of the origin of \eqref{eqg} requires that the origin be globally asymptotically stable and that every solution  $\chi(\chi_0,t)$ satisfies $\chi(\chi_0,t)=\mathbf{0}_n$ for all $t\geq T$, where $T>0$ is a preassigned time instant.
\end{definition}

\begin{lemma}\cite{wangsong2019}\label{lempre}
Consider system \eqref{eqg} and a radially unbounded, continuously differentiable function $V(\chi(t)): \mathcal{R}^n\rightarrow\mathcal{R}^{+}$ with $V(\chi(t))=0\Leftrightarrow\chi(t)= \mathbf{0}_n$. For any  $c>0$, assume that
\begin{flalign}
\dot V(\chi(t))\leq -\left(c+2\frac{\dot{\rho}(t_0,T)}{\rho(t_0,T)}\right)V(\chi(t)),~~~t\geq 0,
\end{flalign}
where
\begin{flalign}\label{rho}
\rho(t_0,T)=\left\{
                     \begin{array}{ll}
                     (\frac{T}{T+t_0-t})^h,~~~{\rm if}~t\in[t_0,T]\\
                      1,~~~~~~~~~~~\rm otherwise,
                     \end{array}
                   \right.
\end{flalign}
and its right-hand derivative
\begin{flalign*}
\dot{\rho}(t_0,T)=\left\{
                     \begin{array}{ll}
                     \frac{h}{T}\rho(t_0,T)^{\frac{1}{h}+1},~{\rm if}~t\in[t_0,T]\\
                      0,~~~~~~~~~~~~~~\rm otherwise,
                     \end{array}
                   \right.
\end{flalign*}
with $h>2$, and $T>0,~t_0\geq 0$ denoting the prescribed horizon and initial time, respectively.
Then, the origin of system \eqref{eqg} is globally prescribed-time stable with settling time $T$. Furthermore,
\begin{flalign*}
V(\chi(t))\left\{
                     \begin{array}{ll}
                     \leq \rho(t_0,T)^{-2}e^{-c(t-t_0)}V(\chi(t_0)),~~~{\rm if}~t\in[t_0,T]\\
                      =0,~~~~~~~~~~~~~~~~~~~~~~~~~~~~~~\rm otherwise.
                     \end{array}
                   \right.
\end{flalign*}
\end{lemma}

 \subsection{Problem description}
Consider a general directed network consisting of $N$ agents, each cooperatively solving the following equality-constrained optimization problem:
\begin{flalign}\label{problem1}
\min_{x\in\mathcal R^n}\sum_{i=1}^{N}f_i(x) ~~{\rm such~that}~~C_ix=b_i,~~ i\in\mathcal I_N,
\end{flalign}
In this setting, agent $i$ has information only of its own cost function $f_i(x)$ and local constraint  $C_ix=b_i$ with $b_i\in \mathcal{R}^{q_i}$.

The following assumptions are imposed for the development of the ZGS optimization algorithm.
\begin{assumption}\label{assg}
The directed network among agents is strongly connected.
\end{assumption}
\begin{assumption}\label{assf}
  Each local function $f_i(x), i\in \mathcal{I}_N$, is twice continuously differentiable,  $\theta_i-$strongly convex with $\theta_i>0$, and has Hessian bounded by $\nabla^2 f_i(x)\leq \Theta_i I_n$ with $\Theta_i>0$.
\end{assumption}

\begin{assumption}\label{fullrank}
  Each matrix $C_i, i\in\mathcal I_N$, has full row-rank, and $\bigcap_{i\in\mathcal I_N}\{x_i|C_ix=b_i\}\neq \emptyset$.
\end{assumption}

\begin{remark}
If Assumptions \ref{assf} and \ref{fullrank} hold,  optimization problem \eqref{problem1} admits a unique minimizer $x^{*}\in \mathcal R^n$.
Particularly, for the problem \eqref{problem1} without the equality constraint, if Assumption \ref{assf} holds, $f(x)$ has a unique minimizer $x^{*}\in \mathcal R^n$ satisfying  that $f(x^*)\leq f(x)$ and $\nabla f(x^*)=0$ \cite{lu2012}.
Assumption \ref{assf} is common in the ZGS-based optimization studies \cite{lu2012,wu2022,wang2020,shifan2025}, while Assumption \ref{fullrank} guarantees that the Hessian of each local Lagrangian is invertible \cite{shiyu2025}.
\end{remark}

\section{Main results}
In this section, a prescribed-time estimator is first constructed to estimate the left eigenvector  associated with the zero eigenvalue of the Laplacian matrix.
Subsequently, two ZGS-based DO algorithms are proposed for optimization problem \eqref{problem1} without or with equality constraints, respectively.

\subsection{Prescribed-time estimator}
First, an estimator is constructed to estimate the left eigenvector  associated with the zero eigenvalue of the Laplacian matrix within the prescribed time:
\begin{flalign}\label{est}
\dot y_i&=-\gamma(t)\sum_{j=1}^Na_{ij}(y_i-y_j),\notag\\
y_i^i(0)&=1,~y_i^j(0)=0,~\forall j\neq i,
\end{flalign}
where $\gamma(t)=\left\{
                     \begin{array}{ll}
                     \beta(t),~t\in [0,T_1)\\
                     0,~~~~~~t\geq T_1
\end{array}
                   \right.$ with $\lim_{t\rightarrow T_1^{-}}\int_{0}^t\beta(\tau)d\tau=+\infty$, and $y_i=(y_i^1,y_i^2,\cdots,y_i^N)^T,~i\in\mathcal I_N.$
                   
With $y=(y_1^T,y_2^T,\cdots,y_N^T)^T$, \eqref{est} can be expressed in the compact form
\begin{flalign}\label{y}
&\dot y=-\gamma(t)(L\otimes I_N)y,\notag\\
&(y_1(0),\cdots,y_N(0))=I_N.
 \end{flalign}
 
 The following Lemma shows that $y$ can estimate the left eigenvector $\omega$ associated with the eigenvalue 0 of $L$ within the present time $T_1$.
 \begin{lemma}\label{lemeig}
Under Assumption \ref{assg}, the estimator \eqref{est} guarantees that
$y_i^i=\omega_i, \forall t\geq T_1, i\in\mathcal I_N$, where $\omega_i$ is given in Lemma \ref{lemL}.
 \end{lemma}
\begin{proof}
  From the definition of $\gamma(t)$, when $t\in[0,T_1)$, one has
  \begin{flalign}\label{y2}
\dot y=-\beta(t)(L\otimes I_N)y.
 \end{flalign}

The explicit solution of \eqref{y2} is 
 \begin{flalign}\label{y3}
y(t)&=e^{\int_{0}^{t}-\beta(\tau)(L\otimes I_N)d\tau}y(0)\nonumber\\
    &=e^{-(L\otimes I_N)\int_{0}^{t}\beta(\tau)d\tau}y(0).
 \end{flalign}
As $t\rightarrow T_1^-,~\int_{0}^{t}\beta(\tau)d\tau\rightarrow +\infty$.  Lemma \ref{lemL} guarantees that  $\lim_{t\rightarrow T_1^-}e^{-L\int_{0}^{t}\beta(\tau)d\tau}=\mathbf{1}_N\omega^T$. Moreover, $\lim_{t\rightarrow T_1^-}e^{-(L\otimes I_N)\int_{0}^{t}\beta(\tau)d\tau}y(0)=(\mathbf{1}_N\omega^T\otimes I_N)y(0)=\mathbf{1}_N\otimes \omega.$
 That is, $\lim_{t\rightarrow T_1^-}y_i^i=\omega_i, i\in\mathcal I_N$.
 When $t\geq T_1$, $\dot y=\mathbf{0}_{N^2}$. Hence, $y_i^i=\omega_i, \forall t\geq T_1, i\in\mathcal I_N$.
\end{proof}

\begin{remark}
A large variety of functions satisfy the condition of $\lim_{t\rightarrow T_1^{-}}\int_{0}^t\beta(\tau)d\tau=+\infty$. For example, let $\beta(t)=a+\frac{b}{(T_1-t)^\alpha}$ with $a>0, b>0$ and $\alpha\geq 1$. Then,
  \begin{flalign*}
\int_{0}^t\beta(\tau)d\tau&=\int_{0}^{t}(a+\frac{b}{(T_1-\tau)^\alpha})d\tau\\
&=\left\{
                     \begin{array}{ll}
                     at+\frac{b}{\alpha-1}\bigg(\frac{1}{(T_1-t)^{\alpha-1}}-\frac{1}{T_1^{\alpha-1}}\bigg),&~\alpha>1\\
                     at+b\ln\frac{T_1}{T_1-t},&~\alpha=1,
                     \end{array}
                   \right.\nonumber\\
 \end{flalign*} 
 Hence, $\lim_{t\rightarrow T_1^{-}}\int_{0}^t\beta(\tau)d\tau=+\infty$.
\end{remark}

\subsection{Prescribed-time distributed optimization without constraint}
Now, the problem \eqref{problem1} without the equality constraint is studied. 

The prescribed-time ZGS-based DO algorithm is designed as follows:
\begin{flalign}\label{u}
\dot x_i&=\left\{
                     \begin{array}{ll}
                     -\bigg(c_1+k_1\frac{\dot \rho(0,T_1)}{\rho(0,T_1)}\bigg)\nabla^2f_i(x_i)^{-1}\nabla f_i(x_i),~~~~~~~~~t\in [0,T_1)\\
                      -\bigg(c_2+k_2\frac{\dot \rho(T_1,T_2)}{\rho(T_1,T_2)}\bigg)\nabla^2f_i(x_i)^{-1}y_i^i\sum_{j=1}^Na_{ij}(x_i-x_j),~t\geq T_1,
                     \end{array}
                   \right.
\end{flalign}
where  $c_1>0,c_2>0$, $k_1,k_2$ are positive constants to be designed later, $y_i^i$ is generated by the estimator \eqref{est}, and $T_1,T_2$ are the predefined time instants.

\begin{theorem}\label{th:unconstrained}
Under Assumptions  \ref{assg} and \ref{assf}, for algorithm \eqref{u} with  gains  satisfying $k_1\geq 1, k_2\geq \frac{2 N\Theta}{\lambda_2(\hat L)}$, where $\Theta=\max_{i\in\mathcal{I}_N}\Theta_i$, the prescribed-time DO is achieved, i.e., $x_i=x^*, \forall t\geq T_1+T_2, i\in\mathcal I_N$, with $x^*$ being the unique minimizer of the global cost function $f(x)=\sum_{i=1}^Nf_i(x)$. Furthermore, the control law is uniformly bounded over $[0,+\infty)$. 
\end{theorem}
\begin{proof}
  The proof contains two steps. In step 1, $\lim_{t\rightarrow T_1}x_i=x_i^*, i\in \mathcal I_N$, is proved, where $x_i^*=arg\min_{x}f_i(x)$. In step 2, it is proved that the prescribed-time DO is accomplished within $T=T_1+T_2.$
  
 Step 1:  During $t\in[0,T_1)$, the algorithm  \eqref{u} is
  \begin{flalign}\label{system1}
\dot x_i(t)=-\bigg(c_1+k_1\frac{\dot \rho(0,T_1)}{\rho(0,T_1)}\bigg)\nabla^2f_i(x_i)^{-1}\nabla f_i(x_i), ~~i\in \mathcal{I}_N.
\end{flalign}

 Denote the Lyapunov function $W_i=\frac{1}{2}\big\|\nabla f_i(x_i)\big\|^2, i\in \mathcal{I}_N.$ 
The derivative of $W_i$ is 
\begin{flalign}
\dot W_i=&\nabla f_i(x_i)^T\nabla^2 f_i(x_i)\dot x_i\nonumber\\
=&-\bigg(c_1+k_1\frac{\dot \rho(0,T_1)}{\rho(0,T_1)}\bigg)\nabla f_i(x_i)^T\nabla f_i(x_i)\nonumber\\
=&-2\bigg(c_1+k_1\frac{\dot \rho(0,T_1)}{\rho(0,T_1)}\bigg)W_i\nonumber\\
\leq&-\bigg(2c_1+2\frac{\dot \rho(0,T_1)}{\rho(0,T_1)}\bigg)W_i.
\end{flalign}

From Lemma \ref{lempre}, one gets $W_i(t)=0,\forall t\geq T_1$, and $W_i(t)\leq \rho(0,T_1)^{-2}e^{-2c_1t}W_i(0), \forall t\in [0,T_1).$
Hence, $\lim_{t\rightarrow T_1}\nabla f_i(x_i)=\mathbf{0}_n$ and $||\nabla f_i(x_i)||\leq \sqrt{2}\rho(0,T_1)^{-1}e^{-c_1t}W_i(0)^{0.5}, \forall t\in[0,T_1).$
Consequently, one has $\lim_{t\rightarrow T_1}x_i=x_i^*, i\in \mathcal I_N$, and 
 \begin{flalign*}
 ||\dot x_i||&\leq \bigg(c_1+k_1\frac{\dot \rho(0,T_1)}{\rho(0,T_1)}\bigg)||\nabla^2f_i(x_i)||^{-1}||\nabla f_i(x_i)||\nonumber\\
 &\leq \sqrt{2}\big(c_1\rho(0,T_1)^{-1}+k_1\frac{h}{T_1}\rho(0,T_1)^{\frac{1}{h}-1}\big)\theta_i^{-1}e^{-c_1t}W_i(0)^{0.5}\nonumber\\
 &\leq \sqrt{2}\big(c_1+k_1\frac{h}{T_1}\big)\theta_i^{-1}W_i(0)^{0.5}.
\end{flalign*}
The last inequality  is due to the fact that $0<\rho(0,T_1)^{-1},\rho(0,T_1)^{\frac{1}{h}-1},e^{-c_1t}\leq 1$. Thus, $u_i$ is bounded for $t\in[0,T_1).$

Step 2: For $t\geq T_1$,  one gets $y_i^i=\omega_i$  based on Lemma \ref{lemeig}. Thus, the closed-loop system \eqref{u} is
{\small
  \begin{flalign}\label{system2}
\dot x_i(t)=-\bigg(c_2+k_2\frac{\dot \rho(T_1,T_2)}{\rho(T_1,T_2)}\bigg)\nabla^2f_i(x_i)^{-1}\omega_i\sum_{j=1}^Na_{ij}(x_i-x_j), ~~i\in \mathcal{I}_N.
\end{flalign}
}

Based on Lemma \ref{lemL}, one obtains
\begin{flalign}\label{dsum}
\frac{d}{dt}\sum_{i=1}^N\nabla f_i(x_i)&=-\bigg(c_2+k_2\frac{\dot \rho(T_1,T_2)}{\rho(T_1,T_2)}\bigg)\sum_{i=1}^N\sum_{j=1}^N\omega_i a_{ij}(x_i-x_j)\nonumber\\
&=-\bigg(c_2+k_2\frac{\dot \rho(T_1,T_2)}{\rho(T_1,T_2)}\bigg)((\omega^TL)\otimes I_n)x\nonumber\\
&=\mathbf{0}_n,~\forall t\geq T_1,
\end{flalign}
where $x=(x_1^T,x_2^T,\cdots,x_N^T)^T.$

Because $x_i(T_1)=x_i^*$ and $\nabla f_i(x_i^*)=\mathbf{0}_n$, one obtains $\sum_{i=1}^N\nabla f_i(x_i)=\mathbf{0}_n$ at $t=T_1.$ By \eqref{dsum}, it can be verified that  $\sum_{i=1}^N\nabla f_i(x_i)=\mathbf{0}_n$ for $t\geq T_1$.

Choose the Lyapunov function as 
  \begin{flalign}\label{v2}
V=\sum_{i=1}^N\bigg(f_i(x^*)-f_i(x_i)-\nabla f_i(x_i)^T(x^*-x_i)\bigg).
\end{flalign}
From Assumption \ref{assf} and \eqref{eq:1a}, \eqref{eq:2a}, \eqref{eq:2c}, one obtains $\sum_{i=1}^N \frac{\theta_i}{2}||x_i-x^*||^2\leq V\leq\sum_{i=1}^N \frac{\Theta_i}{2}||x_i-x^*||^2$. Thus, $V$ is positive definite and radially unbounded  with regard to $x_i-x^*$, and $V=0\Leftrightarrow x_i=x^*, i\in\mathcal I_N.$

Differentiating $V$ yields
\begin{flalign*}
\dot V=&-\bigg(c_2+k_2\frac{\dot \rho(T_1,T_2)}{\rho(T_1,T_2)}\bigg)\sum_{i=1}^N\sum_{j=1}^N\omega_i a_{ij}(x_i-x^*)^T(x_i-x_j)\nonumber\\
=&-\bigg(c_2+k_2\frac{\dot \rho(T_1,T_2)}{\rho(T_1,T_2)}\bigg)\tilde x^T(\Omega L\otimes I_n)\tilde x\nonumber\\
=&-\frac{1}{2}\bigg(c_2+k_2\frac{\dot \rho(T_1,T_2)}{\rho(T_1,T_2)}\bigg)\tilde x^T(\hat L\otimes I_n)\tilde x,
\end{flalign*}
where $\tilde x=(\tilde x_1^T,\tilde x_2^T,\cdots,\tilde x_N^T)^T$ with $\tilde x_i=x_i-\bar x,i\in\mathcal I_N$ and  $\bar x=\frac{1}{N}\sum_{j=1}^Nx_j$, and  $\Omega$ is defined in Lemma \ref{lemL}.
Because $\tilde x^T(\mathbf{1}_N\otimes I_n)=\mathbf{0}_n$, invoking Lemma \ref{lemL} yields
\begin{flalign}\label{dotV}
\dot V\leq &-\frac{1}{2N}\lambda_2(\hat L)\bigg(c_2+k_2\frac{\dot \rho(T_1,T_2)}{\rho(T_1,T_2)}\bigg)\tilde x^T\tilde x.
\end{flalign}

Because $\sum_{i=1}^Nf_i(x^*)\leq \sum_{i=1}^Nf_i(\bar x)$ and $\sum_{i=1}^N\nabla f_i(x_i)=\mathbf{0}_n$ for $t\geq T_1$,  it follows from  Assumption \ref{assf} and \eqref{eq:2a}, \eqref{eq:2c} that
\begin{flalign}\label{V}
 V\leq &\sum_{i=1}^N\bigg(f_i(\bar x)-f_i(x_i)-\nabla f_i(x_i)^T(\bar x-x_i)\bigg)\nonumber\\
 \leq & \sum_{i=1}^N\frac{\Theta_i}{2}||\tilde x_i||^2\leq \frac{\Theta}{2}\tilde x^T\tilde x,
\end{flalign}
where $\Theta=\max\{\Theta_1,\Theta_2,\cdots,\Theta_N\}$.

Combining \eqref{dotV} and \eqref{V}, one obtains
\begin{flalign}\label{dotV2}
\dot V\leq &-\frac{1}{2N}\lambda_2(\hat L)\bigg(c_2+k_2\frac{\dot \rho(T_1,T_2)}{\rho(T_1,T_2)}\bigg)\tilde x^T\tilde x\nonumber\\
\leq &-\frac{1}{N\Theta}\lambda_2(\hat L)\bigg(c_2+k_2\frac{\dot \rho(T_1,T_2)}{\rho(T_1,T_2)}\bigg)V\nonumber\\
\leq& -\bigg(\frac{1}{N\Theta}\lambda_2(\hat L)c_2+2\frac{\dot \rho(T_1,T_2)}{\rho(T_1,T_2)}\bigg)V
\end{flalign}
when $k_2\geq \frac{2N\Theta}{\lambda_2(\hat L)}$.

Invoking Lemma \ref{lempre} gives that $V(t)=0,\forall t\geq T_1+T_2$ and $V(t)\leq \rho(T_1,T_2)^{-2}e^{-\bar c_2(t-T_1)}V(T_1)$ for $t\in [T_1,T_1+T_2)$ with $\bar c_2=\frac{1}{N\Theta}\lambda_2(\hat L)c_2$, which implies that $x_i=x^*, \forall t\geq T_1+T_2$. 

Note that $\sum_{i=1}^N \frac{\theta_i}{2}||x_i-x^*||^2\leq V$ implies $\max_{i\in\mathcal I_N}||x_i-x^*||^2\leq \tilde \theta V,$ with $\tilde\theta=2/\theta$ and $\theta=\min\{\theta_1,\theta_2,\cdots,\theta_N\}$. Thus, $\max_{i\in\mathcal I_N}||x_i-x^*||\leq \sqrt{\tilde\theta V}\leq \sqrt{\tilde\theta}\rho(T_1,T_2)^{-1}e^{-0.5\bar c_2(t-T_1)}V(T_1)^{0.5}$ for $t\in[T_1,T_1+T_2)$.
Consequently, 
 \begin{flalign*}
 ||\dot x_i||&\leq \bigg(c_2+k_2\frac{\dot \rho(T_1,T_2)}{\rho(T_1,T_2)}\bigg)||\nabla^2f_i(x_i)||^{-1}\omega_i\sum_{j=1}^Na_{ij}||x_i-x_j||\nonumber\\
 &\leq \bigg(c_2+k_2\frac{\dot \rho(T_1,T_2)}{\rho(T_1,T_2)}\bigg)\theta_i^{-1}\omega_i\sum_{j=1}^N2a_{ij}\max_{i\in\mathcal I_N}||x_i-x^*||\nonumber\\
 &\leq l_i\left(c_2\rho(T_1,T_2)^{-1}+k_2\frac{h}{T_2}\rho(T_1,T_2)^{\frac{1}{h}-1}\right)e^{-0.5\bar c_2(t-T_1)}V(T_1)^{0.5}\nonumber\\
 &\leq l_i\left(c_2+k_2\frac{h}{T_2}\right)V(T_1)^{0.5},
\end{flalign*}
where $l_i=2\sum_{j=1}^Na_{ij}\sqrt{\tilde \theta}\theta_i^{-1}$.
The last inequality holds because of $0<\rho(T_1,T_2)^{-1},\rho(T_1,T_2)^{\frac{1}{h}-1},e^{-0.5\bar c_2(t-T_1)}\leq 1$.
Furthermore, $V(T_1)=\sum_{i=1}^N\bigg(f_i(x^*)-f_i(x_i^*)-\nabla f_i(x_i^*)^T(x^*-x_i^*)\bigg)=\sum_{i=1}^N(f_i(x^*)-f_i(x_i^*))$, which is bounded.
Thus, $\dot x_i$ is bounded for $t\in[T_1,T_1+T_2).$ Combining it with Step 1, $\dot x_i$ is bounded for all $t\geq 0.$
\end{proof}
\subsection{Prescribed-time distributed optimization with constraints}
Now, the above design  is extended to the full problem \eqref{problem1} by taking the equality constraints into account. First, the associated Lagrangian function is introduced as
\begin{flalign}\label{lag}
\mathcal{\mathcal{L}}(x,\lambda)=\sum_{i=1}^{N}f_i(x)+\sum_{i=1}^{N}\lambda_i^T(C_ix-b_i)
\end{flalign}
with $\lambda=(\lambda_1,\lambda_2,\cdots,\lambda_N)^T$ and $\lambda_i$ being the Lagrangian multiplier corresponding to $C_ix-b_i.$
It is easy to verify the strong convexity in $x$ and the concavity in $\lambda$ of the Lagrange function \eqref{lag}.
Define the  dual function  $\mathcal{F}(\lambda)=\min_{x\in\mathcal{R}^n}\mathcal{\mathcal{L}}(x,\lambda)$
and the optimal dual argument $\lambda^*=\max_{\lambda\in\mathcal R^q}\mathcal{F}(\lambda)$ with $q=\sum_{i=1}^Nq_i$.
With Assumption \ref{fullrank} in place, the optimal primal-dual point $z^*=(x^*,\lambda^*)$ is unique. By Karush-Kuhn-Tucker (KKT) conditions, $z^*=(x^*,\lambda^*)$ satisfies
\begin{flalign}\label{lageq}
\sum_{i=1}^{N}(\nabla f_i(x^*)+C_i^T\lambda_i^*)&=\mathbf{0}_{n}\nonumber\\
C_ix^*-b_i&=\mathbf{0}_{q_i}.
\end{flalign}
Select a local Lagrangian function $\mathcal{L}_i(x_i,\lambda_i)=f_i(x_i)+\lambda_i^T(C_ix_i-b_i)$.

The distributed ZGS optimization algorithm is proposed for  \eqref{problem1} as follows:
\begin{flalign}\label{u1}
\dot z_i&=\left\{
                     \begin{array}{ll}
                     -\bigg(\iota_1+\kappa_1\frac{\dot \rho(0,T_1)}{\rho(0,T_1)}\bigg)\nabla^2\mathcal{L}_i(z_i)^{-1}\nabla \mathcal{L}_i(z_i),~~~~~~~~~t\in [0,T_1)\\
                      -\bigg(\iota_2+\kappa_2\frac{\dot \rho(T_1,T_2)}{\rho(T_1,T_2)}\bigg)\nabla^2\mathcal{L}_i(z_i)^{-1}
                      \begin{pmatrix}
y_i^i\sum_{j=1}^Na_{ij}(x_i-x_j) \\
\mathbf{0}_{q_i}
\end{pmatrix},~t\geq T_1,
                     \end{array}
                   \right.
\end{flalign}
where $z_i=(x_i,\lambda_i)$, 
$\iota_1>0,\iota_2>0$, $\kappa_1,\kappa_2$ are nonnegative constants to be designed later, $y_i^i$ is generated by the estimator \eqref{est},
and $T_1,T_2$ are the predefined time instants.

To ensure that the proposed distributed algorithm \eqref{u1} is well-defined, the invertibility of the matrix $\nabla^2\mathcal{L}_i(z_i)$  must be guaranteed throughout the evolutionary process. This is true because, under Assumptions \ref{assf} and \ref{fullrank}, the inverse of $\nabla^2\mathcal{L}_i(z_i)$ can be calculated as
\begin{flalign}\label{inh}
\nabla^2\mathcal{L}_i(z_i)^{-1}&=        
\begin{pmatrix}
 \nabla^2f_i(x_i)&C_i^T\\
C_i&0
\end{pmatrix}^{-1}\nonumber\\
&=\begin{pmatrix}
 \nabla^2f_i(x_i)^{-1}-\nabla^2f_i(x_i)^{-1}C_i^TQ_i&Q_i^T\\
Q_i&-S_i^{-1}
\end{pmatrix}
 \end{flalign}
with $S_i=C_i\nabla^2f_i(x_i)^{-1}C_i^T$ and $Q_i=S_i^{-1}C_i\nabla^2f_i(x_i)^{-1}$. 

\begin{theorem}\label{th:constrained}
Under Assumptions  \ref{assg}-\ref{fullrank}, 
if 
 $\kappa_1\geq 1$ and $\kappa_2$ is properly chosen, then the prescribed-time DO can be achieved with the proposed algorithm \eqref{u1}. That is, $x_i=x^*, \forall t\geq T_1+T_2, i\in\mathcal I_N$, with $x^*$ being the unique minimizer of the constrained optimization problem \eqref{problem1}. Furthermore, the control law is uniformly bounded over $[0,+\infty)$.
\end{theorem}
\begin{proof}
Step 1: The first task is to prove that system \eqref{u1} achieves local optimality within the prescribed time $T_1$, that is, $\lim_{t\rightarrow T_1}x_i=x_i^*, i\in \mathcal I_N$, with $x_i^*$ being the unique solution of the local optimization problem: $\min_{x_i\in\mathcal R^n}f_i(x_i)$ such that $C_ix_i=b_i$. 
  
For $t\in[0,T_1)$, the algorithm \eqref{u1} is
  \begin{flalign}\label{2system1}
\dot z_i(t)= -\bigg(\iota_1+\kappa_1\frac{\dot \rho(0,T_1)}{\rho(0,T_1)}\bigg)\nabla^2\mathcal{L}_i(z_i)^{-1}\nabla \mathcal{L}_i(z_i), ~~i\in \mathcal{I}_N.
\end{flalign}

 Denote the Lyapunov function $W_{ci}=\frac{1}{2}\nabla \mathcal{L}_i(z_i)^T\nabla \mathcal{L}_i(z_i), i\in \mathcal{I}_N.$ 
The derivative of $W_{ci}$ is 
\begin{flalign}
\dot W_{ci}=&\nabla \mathcal{L}_i(z_i)^T\nabla^2 \mathcal{L}_i(z_i)\dot z_i\nonumber\\
=&-\bigg(\iota_1+\kappa_1\frac{\dot \rho(0,T_1)}{\rho(0,T_1)}\bigg)\mathcal{L}_i(z_i)^T\mathcal{L}_i(z_i)\nonumber\\
\leq&-\bigg(2\iota_1+2\frac{\dot \rho(0,T_1)}{\rho(0,T_1)}\bigg)W_{ci}.
\end{flalign}
Along the same lines as the proof of Theorem \ref{th:unconstrained}, it follows that $\lim_{t\rightarrow T_1}x_i=x_i^*, i\in \mathcal I_N,$ and $\dot z_i$  is bounded over $[0,T_1)$ by noting that $||\nabla^2\mathcal{L}_i(z_i)^{-1}||$ is bounded.

Step 2: Now, the task is to prove that the optimization can be achieved.
For $t\geq T_1$,  one gets $y_i^i=\omega_i$  based on Lemma \ref{lemeig}. Thus, the closed-loop system \eqref{u1} is
  \begin{flalign}\label{systemc2}
 \dot z_i=-\bigg(\iota_2+\kappa_2\frac{\dot \rho(T_1,T_2)}{\rho(T_1,T_2)}\bigg)\nabla^2\mathcal{L}_i(z_i)^{-1}
                      \begin{pmatrix}
\omega_i\sum_{j=1}^Na_{ij}(x_i-x_j) \\
\mathbf{0}_{q_i}
\end{pmatrix}.
\end{flalign}
Based on Lemma \ref{lemL}, one obtains
\begin{flalign}\label{dsumc}
\frac{d}{dt}\sum_{i=1}^N\nabla \mathcal{L}_i(z_i)&=-\bigg(\iota_2+\kappa_2\frac{\dot \rho(T_1,T_2)}{\rho(T_1,T_2)}\bigg)\begin{pmatrix}
\sum_{i=1}^N\sum_{j=1}^N\omega_i a_{ij}(x_i-x_j) \\
\mathbf{0}_{q_i}
\end{pmatrix}\nonumber\\
&=-\bigg(\iota_2+\kappa_2\frac{\dot \rho(T_1,T_2)}{\rho(T_1,T_2)}\bigg)\begin{pmatrix}
((\omega^TL)\otimes I_n)x \\
\mathbf{0}_{q_i}
\end{pmatrix}\nonumber\\
&=\mathbf{0}_{n+q_i},~\forall t\geq T_1,
\end{flalign}
where $x=(x_1^T,x_2^T,\cdots,x_N^T)^T.$

Based on step 1, $\nabla\mathcal{L}_i(z_i(T_1))=\mathbf{0}_{n+q_i}$,  which implies that $\sum_{i=1}^N\nabla\mathcal{L}_i(z_i(T_1))=\mathbf{0}_{n+q_i}$ at $t=T_1.$ From \eqref{dsumc}, it follows that  $\sum_{i=1}^N\nabla \mathcal L_i(z_i)=\mathbf{0}_{n+q_i}$ for $t\geq T_1$.
Thus, $\sum_{i=1}^N\nabla_{x_i} \mathcal L_i(z_i)=\mathbf{0}_{n}$ and $\sum_{i=1}^N\nabla_{\lambda_i} \mathcal L_i(z_i)=\mathbf{0}_{q_i}$ for $t\geq T_1$. Moreover, based on \eqref{inh}, one obtains
\begin{flalign}\label{2system3}
\dot x_i(t)=&-\bigg(\iota_2+\kappa_2\frac{\dot \rho(T_1,T_2)}{\rho(T_1,T_2)}\bigg)P_i(x_i)\omega_i\sum_{j=1}^Na_{ij}(x_i-x_j), ~~i\in \mathcal{I}_N,
\end{flalign}
where $P_i(x_i)=\nabla^2f_i(x_i)^{-1}(I_n-C_i^TQ_i)$.
Hence, $\frac{d}{dt}\nabla_{\lambda_i} \mathcal{L}_i(z_i)=C_i\dot x_i=\mathbf{0}_{q_i}$ where the equality follows from $Q_i=S_i^{-1}C_i\nabla^2f_i(x_i)^{-1}$ and $S_i=C_i\nabla^2f_i(x_i)^{-1}C_i^T$. Consequently, the constraint $C_ix_i=b_i, i\in\mathcal I_N,$ remains satisfied for all $t\geq T_1$ because $C_ix_i(T_1)=b_i$.

Based on the above analysis, the conditions of 
$\sum_{i=1}^N\nabla_{x_i} \mathcal L_i(x_i)=\mathbf{0}_{n}$, $C_ix_i=b_i, i\in\mathcal I_N,$ are satisfied $\forall t\geq T_1$.
Therefore, to prove that $x_i$ converges to  $x^*$, it suffices to show that system \eqref{2system3} can achieve consensus.

Choose the Lyapunov function as 
  \begin{flalign}\label{2v2}
V_{c1}=\sum_{i=1}^N\bigg(f_i(x^*)-f_i(x_i)-\nabla f_i(x_i)^T(x^*-x_i)\bigg).
\end{flalign}
From Assumption \ref{assf} and \eqref{eq:1a}, \eqref{eq:2a}, \eqref{eq:2c},  one obtains $\sum_{i=1}^N \frac{\theta_i}{2}||x_i-x^*||^2\leq V_{c1}\leq\sum_{i=1}^N \frac{\Theta_i}{2}||x_i-x^*||^2$. Thus, $V_{c1}$ is positive definite and radially unbounded  with regard to $x^*-x_i$, and $V_{c1}=0\Leftrightarrow x_i=x^*, i\in\mathcal I_N.$

The derivative of $V_{c1}$ along \eqref{2system3} is 
{\small\begin{flalign*}
\dot V_{c1}=-\bigg(\iota_2+\kappa_2\frac{\dot \rho(T_1,T_2)}{\rho(T_1,T_2)}\bigg)\sum_{i=1}^N\sum_{j=1}^N\omega_i a_{ij}(x_i-x^*)^T(I_n-C_i^TQ_i)(x_i-x_j).
\end{flalign*}}
Because $C_i(x_i-x^*)=C_ix_i-b_i=0$ for all $t\geq T_1$, one obtains
\begin{flalign*}
\dot V_{c1}=&-\bigg(\iota_2+\kappa_2\frac{\dot \rho(T_1,T_2)}{\rho(T_1,T_2)}\bigg)\sum_{i=1}^N\sum_{j=1}^N\omega_i a_{ij}(x_i-x^*)^T(x_i-x_j)\nonumber\\
=&-\bigg(\iota_2+\kappa_2\frac{\dot \rho(T_1,T_2)}{\rho(T_1,T_2)}\bigg)\breve x^T(\Omega L\otimes I_n)\breve x\nonumber\\
=&-\frac{1}{2}\bigg(\iota_2+\kappa_2\frac{\dot \rho(T_1,T_2)}{\rho(T_1,T_2)}\bigg)\breve x^T(\hat L\otimes I_n)\breve x\leq 0,
\end{flalign*}
where $\breve x=(\breve x_1^T,\breve x_2^T,\cdots,\breve x_N^T)^T$ with $\breve x_i=x_i-x^*,i\in\mathcal I_N$. Thus, $x_i$ is bounded.

Next, an auxiliary estimate is established, which will be used to relate the disagreement among agents to the distance from their common feasible set. Define
$$\mathcal S_i=\{z\in\mathbb R^n:C_i z=b_i\},$$
$$\mathcal X=\mathcal S_1\times\cdots\times\mathcal S_N\subset\mathbb R^{Nn},$$
$$\mathcal C=\{1_N\otimes z:z\in\mathbb R^n\},$$
and
$$\mathcal X_c=\mathcal X\cap\mathcal C=\left\{1_N\otimes z:z\in\bigcap_{i=1}^N\mathcal S_i\right\}.$$
By Assumption \ref{fullrank}, $\bigcap_{i=1}^N\mathcal S_i\neq\emptyset$, and hence $\mathcal X_c\neq\emptyset$.

Let
$$\mathcal A=\operatorname{diag}(C_1,\ldots,C_N),\qquad b=(b_1^T,b_2^T,\ldots,b_N^T)^T.$$
Then
$$\mathcal X=\{x\in\mathbb R^{Nn}:\mathcal A x=b\}.$$
Moreover, define
$$\Pi=I_N-\frac{1}{N}1_N1_N^T,\qquad E=\Pi\otimes I_n.$$
Since $Ex=0$ with $x=(x_1^T,x_2^T\ldots,x_N^T)^T$ results in $x_1=\ldots=x_N=\bar x$, one has
$$\mathcal C=\{1_N\otimes z:z\in\mathbb R^n\}=\{x:E x=0\}.$$
It follows that
\begin{flalign}\label{dist_x_C}
\operatorname{dist}^2(x,\mathcal C)=\min_{z\in\mathbb R^{n}}\sum_{i=1}^N\|x_i-z\|^2=\sum_{i=1}^N\|x_i-\bar x\|^2=\|Ex\|^2,
\end{flalign}
where $x=(x_1^T,x_2^T\ldots,x_N^T)^T$.
Therefore,
$$\mathcal X_c=\{x:\mathcal A x=b,\ Ex=0\}.$$
Equivalently,
\begin{flalign}\label{set_Xc}
\mathcal X_c=\{x:\mathcal Hx=\eta\},
\end{flalign}
where
$$\mathcal H=
\begin{bmatrix}
\mathcal A\\
E
\end{bmatrix},
\qquad
\eta=
\begin{bmatrix}
b\\
0
\end{bmatrix}.$$
Since $\mathcal X_c\neq\emptyset$, the linear equation $\mathcal Hx=\eta$ has at least one solution. For  $x\in\mathbb R^{Nn}$, let
$$r=\mathcal Hx-\eta.$$
There exists an $x_0\in\mathcal X_c$ such that $\mathcal Hx_0=\eta$. Hence,
\begin{flalign}\label{r_in_range_H}
r=\mathcal Hx-\eta
=
\mathcal Hx-\mathcal Hx_0
=
\mathcal H(x-x_0)
\in \operatorname{Range}(\mathcal H).
\end{flalign}
Denote $\mathcal H^+$ the Moore-Penrose inverse of $\mathcal H$, which satisfies $\mathcal H\mathcal H^+\mathcal H=\mathcal H$.
Then, it follows that
$$\mathcal H\mathcal H^+r=\mathcal H\mathcal H^+\mathcal H(x-x_0)=\mathcal H(x-x_0)=r.$$
Now, define
$$z=x-\mathcal H^+r.$$
Then
$$\mathcal Hz
=
\mathcal Hx-\mathcal H\mathcal H^+r
=
\mathcal Hx-r
=
\eta.$$
Thus, $z\in\mathcal X_c$. By the definition of the distance of a point to a set, one has
\begin{flalign}\label{dist_x_Xc}
 \operatorname{dist}(x,\mathcal X_c)
\le
\|x-z\|
=
\|\mathcal H^+r\|
=
\|\mathcal H^+(\mathcal Hx-\eta)\|.
\end{flalign}
Consequently,
\begin{flalign}\label{dist_x_Xc:2}
\operatorname{dist}(x,\mathcal X_c)
\le
\|\mathcal H^+\|\,\|\mathcal Hx-\eta\|.
\end{flalign}
In particular, for any $x\in\mathcal X$, one has $\mathcal A x=b$, and hence
\begin{flalign*}
\mathcal Hx-\eta
=
\begin{bmatrix}
\mathcal A x-b\\
Ex
\end{bmatrix}
=
\begin{bmatrix}
0\\
Ex
\end{bmatrix}.
\end{flalign*}
Therefore,
\begin{flalign*}
\operatorname{dist}(x,\mathcal X_c)
\le
\|\mathcal H^+\|\,\|Ex\|
=
\|\mathcal H^+\|\operatorname{dist}(x,\mathcal C).
\end{flalign*}
This implies that
\begin{flalign}\label{dist_x_Xc:3}
\operatorname{dist}^2(x,\mathcal X_c)
\le
\tau \operatorname{dist}^2(x,\mathcal C),
\qquad \forall x\in\mathcal X,
\end{flalign}
where $\tau=\|\mathcal H^+\|^2$.

For $t\ge T_1$, the second-stage dynamics preserves the local equality constraints, and hence
$$
C_i x_i=b_i,\qquad i\in\mathcal I_N.
$$
Thus,
$$
x=(x_1^T,x_2^T,\ldots,x_N^T)^T\in\mathcal X.
$$
Within the above error bound, there exists a point $x_c\in\bigcap_{i=1}^N\mathcal S_i$, which depends on the value of $x$, such that
\begin{flalign}\label{bound_||xi-xc||}
\sum_{i=1}^N\|x_i-x_c\|^2\le\tau \operatorname{dist}^2(x,\mathcal C).
\end{flalign}
Since $\operatorname{dist}^2(x,\mathcal C)=\sum_{i=1}^N\|x_i-\bar x\|^2$,
one obtains
\begin{flalign}\label{bound_||xi-xc||:2}
\sum_{i=1}^N\|x_i-x_c\|^2\le\tau\sum_{i=1}^N\|x_i-\bar x\|^2.
\end{flalign}

The next task is to  estimate the Lyapunov function
\begin{flalign*}
V_{c1}
=
\sum_{i=1}^N
\bigg(
f_i(x^*)-f_i(x_i)
-\nabla f_i(x_i)^T(x^*-x_i)
\bigg).
\end{flalign*}
Recall that the conditions
$\sum_{i=1}^N\nabla_{x_i} \mathcal L_i(x_i)=\mathbf{0}_{n}$, $C_ix_i=b_i, i\in\mathcal I_N,$ are satisfied after $t\geq T_1$.
Since
\begin{flalign*}
\nabla_{x_i}\mathcal L_i(x_i,\lambda_i)
=
\nabla f_i(x_i)+C_i^T\lambda_i,
\end{flalign*}
one has
$$
\sum_{i=1}^N
(
\nabla f_i(x_i)+C_i^T\lambda_i
)
=0.
$$
Because both $x_c$ and $x^*$ are in the set $\bigcap_{i=1}^N\mathcal S_i$, one has
\begin{flalign*}
C_i(x_c-x^*)=0,\qquad i\in\mathcal I_N.
\end{flalign*}
Thus,
\begin{flalign*}
0=\sum_{i=1}^N(\nabla f_i(x_i)+C_i^T\lambda_i)^T(x_c-x^*)=\sum_{i=1}^N\nabla f_i(x_i)^T(x_c-x^*).
\end{flalign*}
It follows that
\begin{flalign}\label{x*-xi}
\sum_{i=1}^N\nabla f_i(x_i)^T(x^*-x_i)=\sum_{i=1}^N\nabla f_i(x_i)^T(x_c-x_i).
\end{flalign}

Since $x^*$ is the optimizer of the constrained problem and $x_c$ is feasible, one has
\begin{flalign*}
\sum_{i=1}^N f_i(x^*)\le\sum_{i=1}^N f_i(x_c).
\end{flalign*}
Therefore,
\begin{flalign*}
V_{c1}
&=
\sum_{i=1}^N
(
f_i(x^*)-f_i(x_i)
-\nabla f_i(x_i)^T(x^*-x_i)
)\\
&\le
\sum_{i=1}^N
(
f_i(x_c)-f_i(x_i)
-\nabla f_i(x_i)^T(x_c-x_i)
).
\end{flalign*}
According to Assumption 2,
\begin{flalign*}
f_i(x_c)-f_i(x_i)-\nabla f_i(x_i)^T(x_c-x_i)\le\frac{\Theta_i}{2}\|x_c-x_i\|^2.
\end{flalign*}
Let $\Theta=\max_{i\in\mathcal I_N}\Theta_i$. Then,
\begin{flalign}\label{bound_Vc1}
V_{c1}&=\sum_{i=1}^N\bigg(f_i(x^*)-f_i(x_i)-\nabla f_i(x_i)^T(x^*-x_i)\bigg)\notag\\
&\le\sum_{i=1}^N\frac{\Theta_i}{2}\|x_c-x_i\|^2\le\frac{\Theta}{2}\sum_{i=1}^N\|x_c-x_i\|^2\notag\\
&\le\frac{\Theta\tau}{2}\sum_{i=1}^N\|x_i-\bar x\|^2=\frac{\Theta\tau}{2}\tilde x^T\tilde x.
\end{flalign}

Recalling the definition of $\breve x$ and $\tilde x$, one has
\begin{flalign*}
\breve x^T(\hat L\otimes I_n)\breve x=\tilde x^T(\hat L\otimes I_n)\tilde x\ge\frac{\lambda_2(\hat L)}{N}\tilde x^T\tilde x.
\end{flalign*}
Thus,
\begin{flalign}\label{bound_dot_Vc1}
\dot V_{c1}=&-\frac{1}{2}\bigg(\iota_2+\kappa_2\frac{\dot \rho(T_1,T_2)}{\rho(T_1,T_2)}\bigg)\breve x^T(\hat L\otimes I_n)\breve x\notag\\
        \leq&-\frac{1}{2}\bigg(\iota_2+\kappa_2\frac{\dot \rho(T_1,T_2)}{\rho(T_1,T_2)}\bigg)\frac{\lambda_2(\hat L)}{N}\tilde x^T\tilde x\notag\\
        \leq&-\frac{\lambda_2(\hat L)}{N\Theta\tau}\left(\iota_2+\kappa_2\frac{\dot\rho(T_1,T_2)}{\rho(T_1,T_2)}\right)V_{c1}.
\end{flalign}
If $\kappa_2\ge\frac{2N\Theta\tau}{\lambda_2(\hat L)}$,
then
\begin{flalign}\label{bound_dot_Vc1:2}
\dot V_{c1}\le-\left(\bar\iota_2+2\frac{\dot\rho(T_1,T_2)}{\rho(T_1,T_2)}\right)V_{c1},
\end{flalign}
where $\bar\iota_2=\frac{\lambda_2(\hat L)}{N\Theta\tau}\iota_2>0$.
By Lemma 2, $V_{c1}(t)=0, \forall t\ge T_1+T_2$. Therefore,
$$x_i(t)=x^*,~\forall t\ge T_1+T_2,\ i\in\mathcal I_N.$$
Since the boundedness of $\dot x$ can be verified in the same manner as in Theorem \ref{th:unconstrained}, the details are omitted.
\end{proof}
\begin{remark}\label{rem3}
  If $\kappa_1\geq 1, \kappa_2=0$, then $x_i$ will converge to $x^*$  asymptotically, where $x^*$ is the unique solution of the constrained optimization problem \eqref{problem1}.
\end{remark}
\section{ Numerical simulation}
The effectiveness of the prescribed-time ZGS-based optimization algorithms \eqref{u} and \eqref{u1} is verified through two numerical simulations presented in this section.

\begin{figure}[t!]
\begin{center}
\includegraphics[width=5cm]{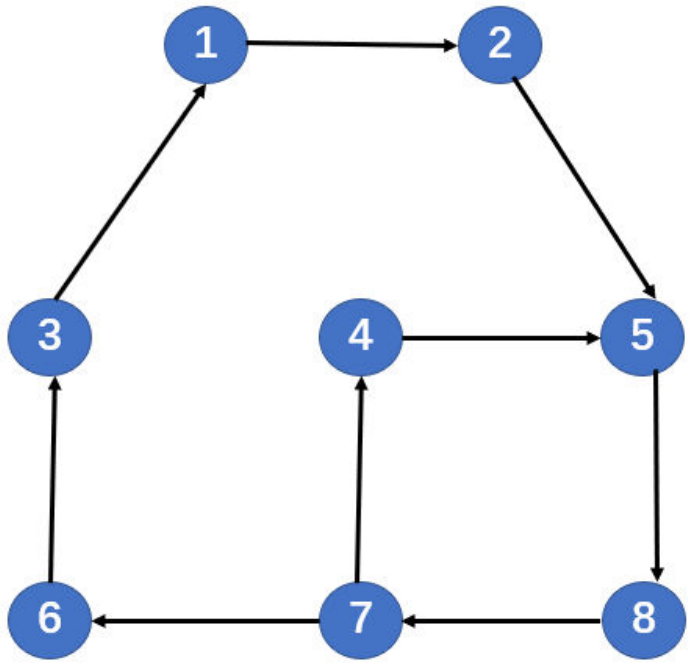}
\caption{Unbalanced directed graph $\mathcal G$.}\label{graph}
\end{center}
\end{figure}

\begin{figure}[t!]
\begin{center}
\includegraphics[width=8cm]{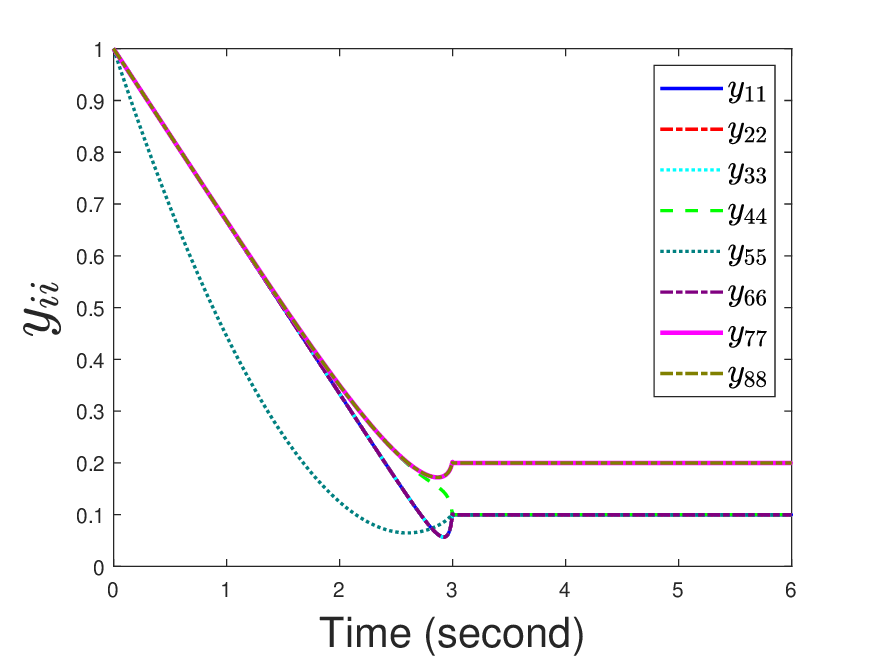}
\caption{Trajectories of the estimators $y_i^i, i\in\mathcal I_8$.}\label{fy}
\end{center}
\end{figure}

Consider a MAS consisting of $8$ agents with a directed communication topology as depicted in Fig. \ref{graph}. Let $\gamma(t)=\left\{
                     \begin{array}{ll}
                     \frac{1}{T_1-t},~t\in [0,T_1)\\
                     0,~~~~~~t\geq T_1
\end{array}
                   \right.$ in \eqref{est}. Figure \ref{fy} plots the trajectories of the estimators $y_i^i, i\in\mathcal I_8$, demonstrating that the vector   $(y_1^1,y_2^2,\cdots,y_N^N)^T$ converges to the left eigenvector  $\omega=[0.1,0.1,0.1,0.1,0.1,0.1,0.2,0.2]^T$  associated with the zero eigenvalue of the Laplacian matrix $L$ within the prescribed time $T_1=3$s.
\begin{example}
The local cost functions are $f_1(x_1)=x_{11}^2+(x_{12}+1.5)^2+x_{11}x_{12}, f_2(x_2)=(x_{21}-0.5)^2+0.5(x_{22}-2)^2+0.5x_{21}x_{22},f_3(x_3)=2(x_{31}-2)^2+(x_{32}-0.5)^2+0.5x_{31}x_{32}+0.4\sin(x_{31}+0.2),
f_4(x_4)=(x_{41}+0.8)^2+(x_{42}+1.6)^2+0.2x_{41}x_{42}+0.2\cos(x_{42}+0.5),f_5(x_5)=(x_{51}-1.8)^2+(x_{52}+1.6)^2+ln(0.2x_{51}^2+0.5)+ln(0.2x_{52}^2+0.6),
f_6(x_6)=(x_{61}-2)^2+(x_{62}+1.8)^2,f_7(x_7)=(x_{71}-1)^2+(x_{72}-0.5)^2+0.3x_{71}x_{72},f_8(x_8)=(x_{81}-2)^2+(x_{82}+3)^2+0.2x_{81}x_{82}+0.2e^{-0.4x_{81}^2}.$
It can be verified that the local cost functions satisfy Assumption \ref{assf} with $(\theta_1,\theta_2,\cdots,\theta_8)=(1,0.7,1.8,1.6,1.9,2,1.7,1.7)$ and $(\Theta_1,\Theta_2,\cdots,\Theta_8)=(3,2.2,4.5,2.4,2.8,2,2.3,2.3)$. Moreover, the local minimizers are $x_1^*=(1,-2)^T,x_2^*=(0,2)^T,x_3^*\simeq(2.0662,-0.0165)^T,x_4^*\simeq(-0.6374,-1.6266)^T,x_5^*\simeq(1.4844,-1.3215)^T,x_6^*=(2,-1.8)^T,x_7^*\simeq(0.9463,0.3580)^T,
x_8^*\simeq(2.3442,-3.2344)^T$, and the unique global minimizer of $f(x)=\sum_{i=1}^8f_i(x)$ is $x^*\simeq(1.3182,-1.2098).$

Choose parameters $h=2.1$ for \eqref{rho}, $c_1=k_1=c_2=1,k_2=35$ for \eqref{u}. The initial states $x(0)$ are randomly selected from the interval $[-3,3]$. Let $T_1=3$s and $T_2=5$s.
Figure \ref{x} displays the state trajectories of the distributed prescribed-time optimization algorithm \eqref{u}. It confirms that every agent first tracks its local minimizer at $T_1=3$s and subsequently reaches the global minimizer $x^*$ at the user-specified time $T_1+T_2=8$s.

 \begin{figure}[t!]
\begin{center}
\includegraphics[width=8cm]{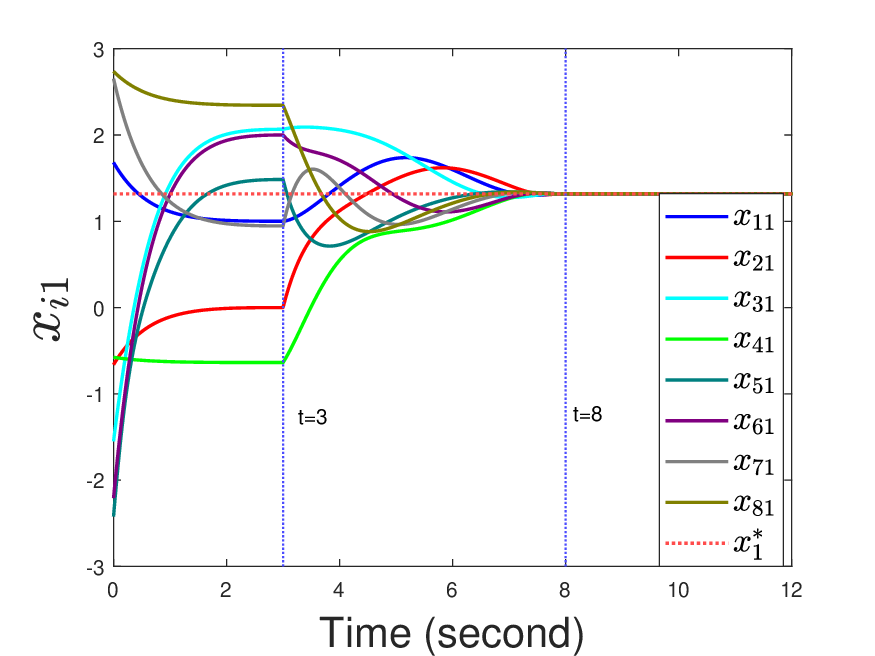}
\includegraphics[width=8cm]{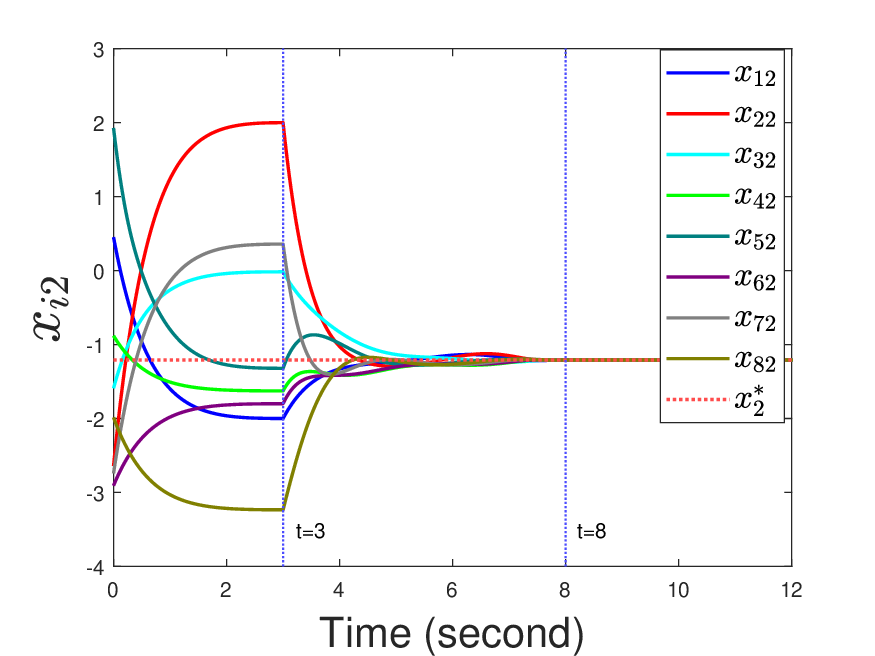}
\caption{Trajectories of the states under the  distributed prescribed-time optimization algorithm \eqref{u}.}\label{x}
\end{center}
\end{figure}
\end{example}

\begin{example}
Consider the equality-constrained DO problem \eqref{problem1} comprised of $N=8$ agents. 
 The local cost function is $f_i(x)=||x||^2-i*\mathbf{1}_3^Tx+\frac{1}{2}\sin(0.1i*\mathbf{1}_3^Tx), x\in\mathcal R^3, i\in\mathcal I_N,$ and the equality constraint
$C_ix=b_i$ corresponds to the partition given as follows:
$$C = \left[\begin{array}{ccc}
 1 & 0 &  0 \\ \hdashline
 0 &  1 &  0  \\ \hdashline
0 &  0 & 1  \\ \hdashline
1 &  1 &  0  \\ \hdashline
1 &  0 & 1  \\ \hdashline
0 &  1 &  1  \\ \hdashline
1 &  1 & 1  \\ \hdashline
2 & 3 & 4 
\end{array}\right],
b = \left[\begin{array}{c}
1 \\ \hdashline
2 \\ \hdashline
3 \\ \hdashline
3 \\ \hdashline
4 \\ \hdashline
5 \\ \hdashline
6\\ \hdashline
20\\ 
\end{array}\right].$$
It is straightforward to verify that the Hessian of each local function is given by $$\nabla^2f_i(x_i)=2I_3-0.005i^2\sin(0.1i\mathbf{1}_3^Tx)\mathbf{1}_3\mathbf{1}_3^T,$$ 
which satisfies the uniform bound $I_3\leq\nabla^2f_i(x_i)\leq 2I_3$.
Moreover, the optimal solution is  $x^*=(1,2,3)$.

The parameters are chosen as follows: $h=2.1$ for \eqref{rho}, $\iota_1=2, \kappa_1=1,\iota_1=4,\kappa_2=30$ for \eqref{u1}. The initial states $x(0)$ and $\lambda(0)$ are randomly selected from the interval $[-3,3]$. Let $T_1=3$s and $T_2=5$s.  Figure \ref{conx} shows the first dimension component of the state trajectories generated by the distributed prescribed-time equality-constrained optimization algorithm \eqref{u1}. It confirms that every agent first tracks its local minimizer at $T_1=3$s and subsequently reaches the global minimizer $x^*$ at the user-specified time $T_1+T_2=8$s.
Figure~\ref{conlam} depicts the trajectories of the Lagrange multipliers. It can be observed that each  $\lambda_{i}, i\in\mathcal I_8,$ converges to a constant value after 8s.
The tracking error is defined as $error_x=\sqrt{\sum_{i=1}^8||x_i-x^*||^2}$.
The corresponding error trajectories  $error_x$ for both prescribed-time and asymptotic algorithms are shown in Fig. \ref{conerror}. As illustrated in the comparative results, the asymptotic algorithm (i.e., $\kappa_2=0$ in \eqref{u1}, as discussed in Remark~\ref{rem3}) exhibits a relatively slow convergence rate. In contrast, the proposed prescribed-time algorithm achieves significantly faster convergence, clearly demonstrating its superiority.
 \begin{figure}[t!]
\begin{center}
\includegraphics[width=8cm]{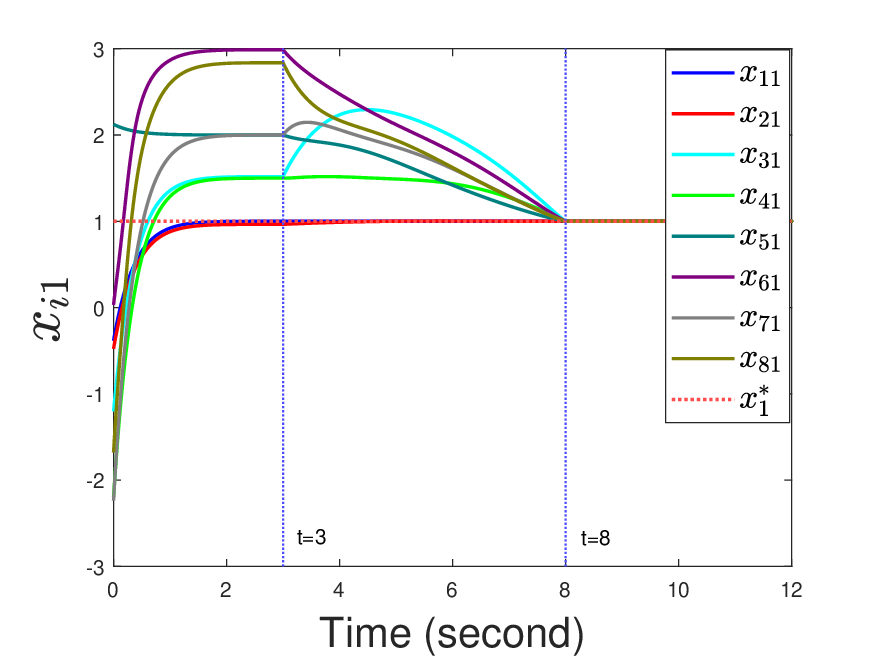}
\caption{Trajectories of the states $x_{i1}, i\in\mathcal I_8$ under the  distributed prescribed-time equality-constrained optimization algorithm \eqref{u1}.}\label{conx}
\end{center}
\end{figure}

 \begin{figure}[t!]
\begin{center}
\includegraphics[width=8cm]{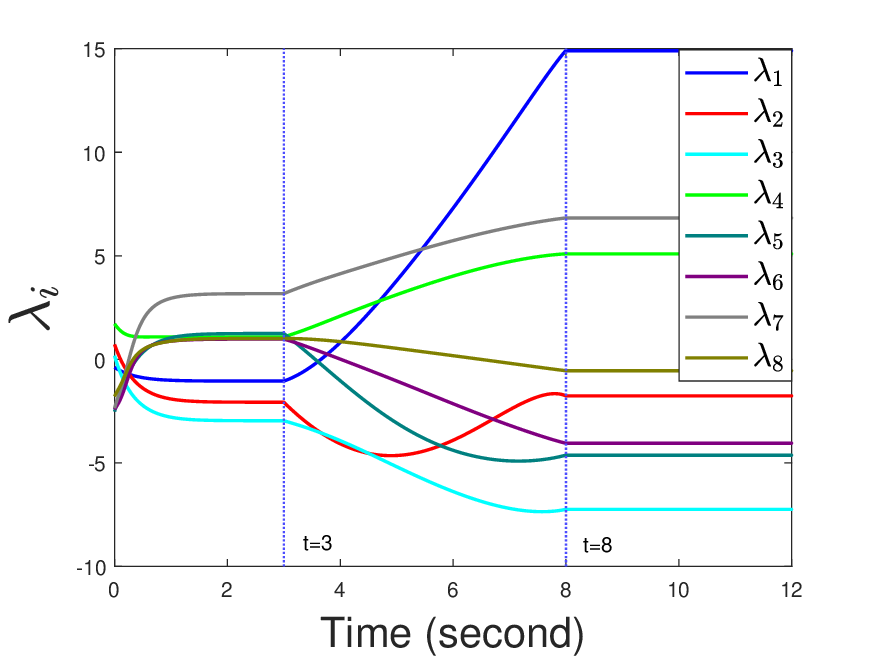}
\caption{Trajectories of  Lagrangian multiplier $\lambda_{i}, i\in\mathcal I_8$ under the  distributed prescribed-time equality-constrained optimization algorithm \eqref{u1}.}\label{conlam}
\end{center}
\end{figure}

 \begin{figure}[t!]
\begin{center}
\includegraphics[width=8cm]{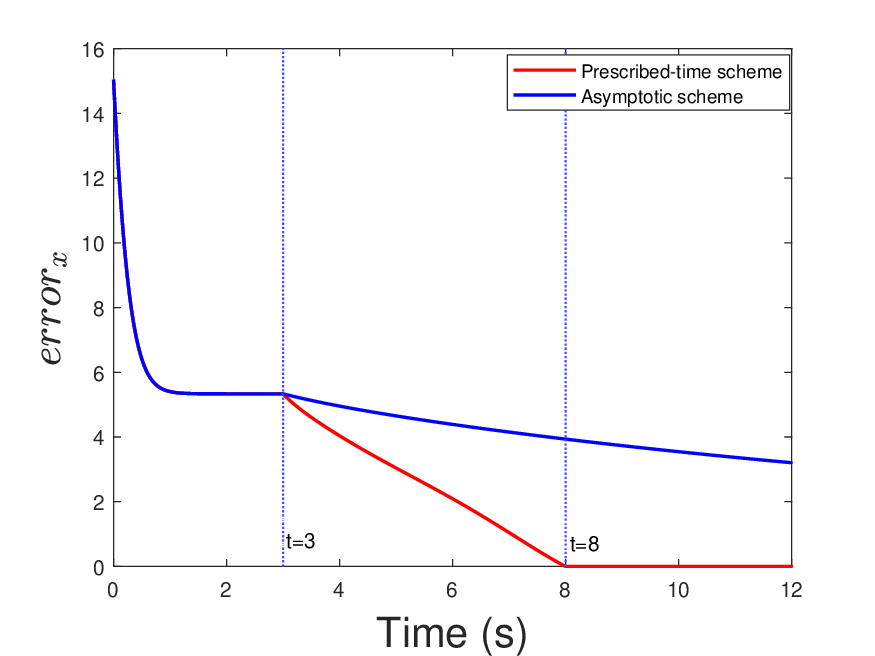}
\caption{Error trajectories under the prescribed-time scheme \eqref{u1} and the asymptotic scheme ($\kappa_2=0$ in \eqref{u1}).}\label{conerror}
\end{center}
\end{figure}

\end{example}

\section{Conclusion}
In this paper, two enhanced ZGS-based optimization algorithms are proposed without or with equality constraints over weight-unbalanced directed graphs. The ZGS method is extended to general weight-unbalanced digraphs, while ensuring robustness to initial conditions. Unlike existing finite-time DO approaches over digraphs, the designed algorithm in the paper features a simpler structure.  It does not require both in-neighbor and out-neighbor information, nor a distributed average tracking scheme for estimating the global average gradient. Moreover, the proposed algorithms guarantee a convergence time that is uniformly preset and remain independent of both initial conditions and system parameters. Future work includes extending the proposed framework to MASs with higher-order and more complex dynamics.


\begin{thebibliography}{99}
\bibitem{sho2023}O. Shorinwa, R. N. Haksar, P. Washington, and M. Schwager, ``Distributed multirobot task assignment via consensus ADMM," {\it IEEE Trans. Robot.,} vol. 39, no. 3, pp. 1781-1800, Jun. 2023.
\bibitem{zhu2021}Y. Zhu, W. Ren, W. Yu, and G. Wen, ``Distributed resource allocation over directed graphs via continuous-time algorithms," {\it IEEE Trans. Syst., Man, Cybern., Syst.,} vol. 51, no. 2, pp. 1097-1106, 2021.

\bibitem{lu2012}J. Lu and C. Tang, ``Zero-gradient-sum algorithms for distributed convex optimization: the continuous-time case," {\it IEEE Trans. Autom. Control,} vol. 57, no. 9, pp. 2348-2354, Sept. 2012.
\bibitem{zhu2019} Y. Zhu, W. Yu, G. Wen, and W. Ren, ``Continuous-time coordination algorithm for distributed convex optimization over weight-unbalanced directed networks," {\it IEEE Trans. Circuits Syst. II, Exp. Briefs,} vol. 66, no. 7, pp. 1202-1206, Jul. 2019.
\bibitem{li2022}L. Li, Y. Yu, X. Li, and L. Xie, ``Exponential convergence of distributed optimization for heterogeneous linear multi-agent systems over unbalanced digraphs," {\it Automatica,} 141: 110259, 2022.
\bibitem{hong2022}H. Hong, S. Baldi, W. Yu, and X. Yu, ``Distributed time-varying optimization of second-order multiagent systems under limited interaction ranges," {\it IEEE Trans. Cybern.,} vol. 52, no. 12, pp. 13874-13886, Dec. 2022.
\bibitem{liuchen2025}J. Liu, S. Chen, P. Wang, S. Cai, C. Xu, and J. Chu, ``Output feedback-based continuous-time distributed PID optimization algorithms,'' {\it IEEE Trans. Netw. Sci. Eng.,} vol. 12, no. 2, pp. 955-969, Mar.-Apr. 2025.  


\bibitem{feng2020}Z. Feng, G. Hu, and C G. Cassandras, ``Finite-time distributed convex optimization for continuous-time multiagent systems with disturbance rejection," {\it IEEE Control Netw. Syst.,}  vol. 7, no. 2, pp. 686-698, Jun. 2020.
\bibitem{wangyu2022}C. Yu, H. Wang, and W. Yu, ``Distributed average tracking problem under directed networks: A distributed estimator-based design," {\it IEEE Control Netw. Syst.,} vol. 9, no. 2, pp. 930-942, Jun. 2022. 
\bibitem{zhu2024}W. Zhu and Q. Wang, ``Distributed finite-time optimization of multi-agent systems with time-varying cost functions under digraphs," {\it IEEE Trans. Netw. Sci. Eng.,} vol. 11, no. 1, pp. 556-565, Jan.-Feb. 2024. 
\bibitem{chenwang2023}M. Chen, D. Wang, X. Wang, Z.-G. Wu, and W. Wang, ``Distributed aggregative optimization via finite-time dynamic average consensus,'' {\it IEEE Trans. Netw. Sci. Eng.,} vol. 10, no. 6, pp. 3223-3231, Nov.-Dec. 2023.      
\bibitem{pol2012}A. Polyakov, ``Nonlinear feedback design for fixed-time stabilization of linear control systems," {\it IEEE Trans. Autom. Control,} vol. 57, no. 8, pp. 2106-2110, Aug. 2012.
    
    
\bibitem{chen2018}G. Chen and Z. Li, ``A fixed-time convergent algorithm for distributed convex optimization in multi-agent systems," {\it Automatica,} vol. 95, pp. 539-543, 2018.
\bibitem{chen2022}G. Chen and Z. Guo, ``Initialization-free distributed fixed-time convergent algorithms for optimal resource allocation," {\it IEEE Trans. Syst., Man, Cybern., Syst.,} vol. 52, no. 2, pp. 845-854, Feb. 2022.
    
\bibitem{wu2022} Z. Wu, Z. Li, and J. Yu, ``Designing zero-gradient-sum protocols for finite-time distributed optimization problem," {\it IEEE Trans. Syst., Man, Cybern., Syst.,} vol. 52, no. 7, pp. 4569-4577, Jul. 2022. 
\bibitem{wang2020} X. Wang, G. Wang, and S. Li, ``A distributed fixed-time optimization algorithm for multi-agent systems," {\it Automatica,} 122: 109289, 2020.

\bibitem{bai2021}H. Dai, J. Jia, L. Yan, X. Fang, and W. Chen, ``Distributed fixed-time optimization in economic dispatch over directed networks," {\it IEEE Trans. Ind. Informat.,} vol. 17, no. 5, pp. 3011-3019, May 2021.
\bibitem{chenyang2022}G. Chen, Q. Yang, Y. Song, and F. L. Lewis, ``Fixed-time projection algorithm for distributed constrained optimization on time-varying digraphs," {\it IEEE Trans. Autom. Control,} vol. 67, no. 1, pp. 390-397, Jan. 2022.
\bibitem{shiyu2025}X. Shi, X. Yu, G.  Wen, and X. Xu, ``Extended zero-gradient-sum approach for constrained distributed optimization with free initialization," {\it IEEE Trans. Syst., Man, Cybern., Syst.,} vol. 55, no. 6, pp. 3824-3834, Jun. 2025.    
    
\bibitem{chen2025}Y. Chen, B. Hao, T. Yu, F. Niu, Y. Shi, and M. Sun, ``Fully distributed prescribed-time optimization with time-varying cost function,"   {\it IEEE Trans. Veh. Technol.,} vol. 74, no. 3, pp. 3627-3637, Mar. 2025.                                   
\bibitem{shifan2025}X. Shi, D. Fan, K. Wang, Y. Wan, and G. Wen, ``Prescribed-time event-triggered distributed optimization with privacy protection over directed networks," {\it Int. J. Robust Nonlinear Control,} early access, Feb. 22, 2025, doi: 10.1002/RNC.7885.
\bibitem{yue2025}Y. Yue, and Q. Liu, ``Distributed predefined-time convergent algorithm for solving time-varying resource allocation problem over directed networks," {\it IEEE Trans. Cybern.,} vol. 55, no. 5, pp. 2463-2473, May 2025.









\bibitem{ol2004} R. Olfati-Saber and R. M. Murray, ``Consensus problems in networks of agents with switching topology and time-delays," {\it IEEE Trans. Autom. Control,} vol. 49, no. 9, pp. 1520-1533, Sep. 2004.
\bibitem{ren2005} W. Ren and R. W. Beard, ``Consensus seeking in multiagent systems under dynamically changing interaction topologies," {\it IEEE Trans. Autom. Control,} vol. 50, no. 5, pp. 655-661, May 2005.
\bibitem{mei2016}J. Mei, W. Ren, and J. Chen, ``Distributed consensus of second-order multi-agent systems with heterogeneous unknown inertias and control gains under a directed graph," {\it IEEE Trans. Autom. Control,} vol. 61, no. 8, pp. 2019-2034, Aug. 2016.



\bibitem{fill1988}A. F. Filippov, {\it Differential Equations With Discontinuous Right-Hand Side, Mathematics and Its Applications (Soviet Series). } Boston, MA, USA: Kluwer, 1988.

\bibitem{goe2008}R. Goebel and R. T. Rockafellar, ``Local strong convexity and local lipschitz continuity of the gradient of convex functions," {\it J. Convex Anal.,} vol. 15, no. 2, pp. 263-270, 2008.
\bibitem{nes2004}Y. Nesterov, {\it Introductory Lectures on Convex Optimization: A Basic Course.} Norwell, MA: Kluwer, 2004
\bibitem{boyd2004}S. Boyd and L. Vandenberghe, {\it Convex Optimization.} New York: Cambridge University Press, 2004.

\bibitem{wangsong2019}Y. Wang, Y. Song, D. J. Hill, and M. Krstic, ``Prescribed-time consensus and containment control of networked multiagent systems," {\it IEEE Trans. Cybern.,} vol. 49, no. 4, pp. 1138-1147, Apr. 2019.


\end{thebibliography}
\end{document}